\documentclass[11pt,a4paper]{article}

\usepackage[T1]{fontenc}
\usepackage[utf8]{inputenc}
\usepackage{lmodern}
\usepackage[margin=28mm]{geometry}
\usepackage{microtype}

\usepackage{amsmath,amssymb,amsthm}
\usepackage{booktabs}
\usepackage{enumitem}
\usepackage{placeins}

\usepackage[hidelinks]{hyperref}
\hypersetup{
  pdftitle={On a coding problem of Harper},
  pdfauthor={Anyuan Tian},
  pdfsubject={Optimal numberings of the hypercube}
}

\numberwithin{equation}{section}
\theoremstyle{plain}
\newtheorem{theorem}{Theorem}[section]
\newtheorem{lemma}[theorem]{Lemma}
\newtheorem{proposition}[theorem]{Proposition}

\theoremstyle{definition}

\newtheorem{example}[theorem]{Example}
\theoremstyle{remark}
\newtheorem{remark}[theorem]{Remark}

\newcommand{\R}{\mathbb R}
\newcommand{\EE}{\mathcal E}
\newcommand{\HH}{\mathcal H}
\newcommand{\VV}{\mathcal V}
\newcommand{\binord}{\mathsf{bin}}
\newcommand{\norm}[1]{\lVert #1\rVert_2}
\newcommand{\Z}{\mathcal Z}
\newcommand{\ip}[2]{\langle #1,#2\rangle}
\newcommand{\B}{\mathcal B}
\newcommand{\faces}{\mathcal F_2}

\setlist[enumerate]{label=\textup{(\roman*)},leftmargin=*,itemsep=3pt}
\allowdisplaybreaks

\begin{document}

\title{On a coding problem of Harper}
\author{Anyuan Tian\thanks{Moscow Institute of Physics and Technology. E-mail \url{tyan.a@mipt.ru}.}}
\date{}

\maketitle

\begin{abstract}
Let $Q_n=(\{0,1\}^n,E)$ be the $n$-dimensional hypercube, where $E$ consists of the pairs of vertices that differ in exactly one coordinate. For $1\le r\le\infty$, we consider the problem of minimizing the $\ell_r$ norm of the vector $(|f(x)-f(y)|)_{\{x,y\}\in E}$ over all bijections $f\colon\{0,1\}^n\to\{0,\ldots,2^n-1\}$. The only values of $r$ for which the minimum was known for every $n$ are $1$, $2$, and $\infty$. Harper asked about the remaining values of $r$. We settle his question for $1<r<2$ by proving that the binary numbering is the unique minimizer up to permutations and complementations of the coordinates.
\end{abstract}

\section{Introduction}\label{sec:intro}

Let $G$ be a finite simple graph with at least one edge. A \emph{numbering} of $G$ is a bijection from $V(G)$ to $\{0,\ldots,|V(G)|-1\}$. For $f\colon V(G)\to\R$, the length of an edge $\{x,y\}$ is $|f(y)-f(x)|$. For $1\le r<\infty$, we define the energies of $f$ by
\[
  \EE_r^G(f)=\sum_{\{x,y\}\in E(G)}|f(y)-f(x)|^r \qquad\text{and}\qquad \EE_\infty^G(f)=\max_{\{x,y\}\in E(G)}|f(y)-f(x)|.
\]

Minimizing $\EE_1^G(f)$ over all numberings $f$ is also referred to as the \emph{minimum linear arrangement problem}, which arises in circuit layout~\cite{DPS}. The minimum of $\EE_\infty^G(f)$ over all numberings is called the \emph{bandwidth} of $G$~\cite{CCDG}. The term comes from a problem studied by structural engineers in the 1950s~\cite[p.~401]{Poon}, namely how to reorder a symmetric matrix so that all its nonzero entries lie within a narrow band around the main diagonal~\cite[Definition~8.3.19]{West}.

For $n\ge1$, let $Q_n=(V,E)$ be the $n$-dimensional hypercube, where $V=\{0,1\}^n$ and $E$ consists of the unordered pairs of vertices that differ in exactly one coordinate. For brevity, we denote $\EE_r^{Q_n}$ by $\EE_r$ throughout this paper. The \emph{binary numbering} of $Q_n$ is defined by $\binord(x)=\sum_{i=0}^{n-1}2^i x_i$ for every $x=(x_0,\ldots,x_{n-1})\in V$.

Harper~\cite[Preface, p.~xiv, and Section~1.4]{Harper} traces his study of numberings of $Q_n$ to a summer job at the Jet Propulsion Laboratory in 1962. His supervisor, Ed Posner, asked him to study a coding problem arising from the transmission of lunar images to Earth. For an image with $2^n$ gray levels, a numbering $f$ specifies a code by assigning to each gray level $j$ the binary word $x=f^{-1}(j)$. If a single bit changes in transmission, the received word $y$ is adjacent to $x$ in $Q_n$, and the absolute error in the decoded gray level is precisely the edge length $|f(y)-f(x)|$. Thus $\EE_1(f)$ is proportional to the average absolute error in gray level over all single-bit changes, while $\EE_\infty(f)$ is the largest possible such error.

Harper~\cite[Section~4.6, p.~67]{Harper} further asked which numberings of $Q_n$ minimize $\EE_r$ for the intermediate exponents $1<r<\infty$. To the best of our knowledge, the minimum of $\EE_r$ was previously known in every dimension only for $r=1,2,\infty$.

\begin{itemize}
\item $r=1$. Harper~\cite{Harper64} reduced the minimization of $\EE_1$ to the edge-isoperimetric problem on $Q_n$. For $S\subseteq V$, let $\partial S$ be the set of edges with exactly one endpoint in $S$. For $0\le k\le 2^n$, let $I_k=\{x\in V:\binord(x)<k\}$. The edge-isoperimetric inequality for the hypercube, due to Harper~\cite{Harper64}, Lindsey~\cite{Lindsey}, Bernstein~\cite{Bernstein} and Hart~\cite{Hart}, states that
\begin{equation}\label{eq:edge-isoperimetry}
  |\partial S|\ge|\partial I_k| \qquad\text{for every }S\subseteq V\text{ with }|S|=k.
\end{equation}
For a numbering $f$ of $Q_n$, let $S_k=\{x\in V:f(x)<k\}$. An edge $\{x,y\}$ with $f(x)<f(y)$ belongs to $\partial S_k$ precisely when $f(x)<k\le f(y)$, and is therefore counted exactly $f(y)-f(x)$ times in the sum $\sum_{k=1}^{2^n-1}|\partial S_k|$. Since $|S_k|=k$, it follows from~\eqref{eq:edge-isoperimetry} that
\[
  \EE_1(f)=\sum_{k=1}^{2^n-1}|\partial S_k| \ge\sum_{k=1}^{2^n-1}|\partial I_k|=\EE_1(\binord).
\]

\item $r=2$. Harper~\cite[p.~397]{Harper67} conjectured that $\binord$ also minimizes $\EE_2$. This conjecture was proved by Crimmins, Horwitz, Palermo and Palermo~\cite{Crimmins} using harmonic analysis~\cite[Preface, p.~xii, and Section~4.6]{Harper}.

\item $r=\infty$. Harper~\cite[Theorem~1]{Harper66} proved that the \emph{Hales order} minimizes $\EE_\infty$ on $Q_n$. The Hales order lists the vertices $x\in V$ by increasing Hamming weight $\sum_{i=0}^{n-1}x_i$. Among vertices of equal Hamming weight, $x$ precedes $y$ if and only if $\binord(x)>\binord(y)$.

Harper reduced the minimization of $\EE_\infty$ to the vertex-isoperimetric problem on $Q_n$. For $S\subseteq V$, let $\partial_{\mathrm v}S$ be the set of vertices in $V\setminus S$ having a neighbor in $S$. For $0\le k\le 2^n$, let $J_k$ be the initial segment of size $k$ in the Hales order. Harper's vertex-isoperimetric inequality~\cite[Theorem~4.2]{Harper} states that
\[
  |\partial_{\mathrm v}S|\ge|\partial_{\mathrm v}J_k| \qquad\text{for every }S\subseteq V\text{ with }|S|=k.
\]

For any numbering $f$, put $S_k=\{x\in V:f(x)<k\}$. Since every vertex in $\partial_{\mathrm v}S_k$ has a neighbor in $S_k$, its label lies between $k$ and $k-1+\EE_\infty(f)$. Hence
\[
  \EE_\infty(f) \ge \max_{1\le k<2^n}|\partial_{\mathrm v}S_k| \ge \max_{1\le k<2^n}|\partial_{\mathrm v}J_k|.
\]
In the Hales order, $J_k\cup\partial_{\mathrm v}J_k$ is itself an initial segment for every $k$. Hence the Hales order attains the lower bound above. Harper~\cite[p.~393]{Harper66} also stated an explicit formula for the minimum of $\EE_\infty$ on $Q_n$, later proved by Wang, Wu and Dumitrescu~\cite[Theorem~2]{WWD}.
\end{itemize}

Harper~\cite[Section~4.6, p.~67]{Harper} remarked that the methods used to solve these three cases are so different that a common generalization seems unlikely. In this paper, we settle Harper's problem for $1<r<2$.

\begin{theorem}\label{thm:main}
Let $n\ge1$ and $1<r<2$. Every numbering $f$ of $Q_n$ satisfies $\EE_r(f)\ge\nobreak\EE_r(\binord)$. Equality holds if and only if $f$ is obtained from $\binord$ by permuting the coordinates and complementing any subset of them.
\end{theorem}

\section{Two energies and the proof of Theorem~\ref{thm:main}}\label{sec:main}\label{sec:cost}

The binary numbering is known to minimize both $\EE_1$ and $\EE_2$. For $1<r<2$, we would like to reduce the problem, at least in part, to these two endpoint cases. An edge of length $d$ contributes $d^r$ to $\EE_r$. We therefore seek to express $d^r$ as a positive mixture of piecewise-defined functions of $d$, each with a quadratic part and an affine part. For $t>0$ and $a\in\R$, define
\begin{equation}\label{eq:cost}
  \Phi_t(a)=
  \begin{cases}
    a^2,& |a|\le t,\\
    2t|a|-t^2,& |a|>t.
  \end{cases}
\end{equation}
In robust statistics, $\Phi_t/2$ is known as the \emph{Huber loss}~\cite[p.~75]{Huber}. For $d>0$ and $1<r<2$, we have
\begin{equation}\label{eq:mixture}
  \begin{aligned}
    \int_0^\infty \Phi_t(d)t^{r-3}\,dt &=\int_0^d(2td-t^2)t^{r-3}\,dt +\int_d^\infty d^2t^{r-3}\,dt\\
    &=d^r\left(\frac{2}{r-1}-\frac1r+\frac1{2-r}\right) =\frac{2d^r}{r(r-1)(2-r)}.
  \end{aligned}
\end{equation}
For $f\colon V\to\R$ and $t>0$, define
\begin{equation}\label{eq:energies}
  \begin{aligned}
    \HH_t(f)&=\sum_{\{x,y\}\in E}\Phi_t\bigl(f(y)-f(x)\bigr),\\
    \VV_t(f)&=\min_{h\colon V\to\R} \left\{2\sum_{x\in V}\bigl(f(x)-h(x)\bigr)^2+2t\EE_1(h)\right\}.
  \end{aligned}
\end{equation}
The minimum exists since the expression in braces is continuous in $h$ and tends to infinity as $\sum_{x\in V}h(x)^2\to\infty$.

We call $f\colon V\to\R$ \emph{affine} if $f(x)=c+\sum_{i=0}^{n-1}c_ix_i$ for some $c,c_0,\ldots,c_{n-1}\in\R$. The key step in the proof of Theorem~\ref{thm:main} is the following comparison of $\VV_t(f)$ and $\HH_t(f)$.

\begin{proposition}\label{prop:compare}
For every $f\colon V\to\R$ and $t>0$, $ \VV_t(f)\le\HH_t(f).$ Equality holds for every affine $f$. If $t\ge \EE_\infty(f)$, equality holds only for affine $f$.
\end{proposition}
We defer the proof of Proposition~\ref{prop:compare} to Section~\ref{sec:cycle}. The edge-isoperimetric inequality~\eqref{eq:edge-isoperimetry} and a simple rearrangement argument give the following lemma.

\begin{lemma}\label{lem:rearrangement}
For every numbering $f$ of $Q_n$ and every $t>0$, we have $\VV_t(f)\ge\VV_t(\binord)$.
\end{lemma}

\begin{proof}
Fix a numbering $f$ of $Q_n$ and $t>0$. Let $h\colon V\to\R$ attain the minimum defining $\VV_t(f)$, so that
\[
  \VV_t(f)=2\sum_{x\in V}(f(x)-h(x))^2+2t\EE_1(h).
\]
To prove $\VV_t(f)\ge\VV_t(\binord)$, it suffices to find a function $h^*\colon V\to\R$ satisfying
\begin{equation}\label{eq:rearrangement}
  \sum_{x\in V}(\binord(x)-h^*(x))^2 \le\sum_{x\in V}(f(x)-h(x))^2 \quad\text{and}\quad \EE_1(h^*)\le \EE_1(h).
\end{equation}

List the values of $h$, with repetitions, as $b_0\le\cdots\le b_{2^n-1}$ and set $h^*(x)=b_{\binord(x)}$. Thus $h^*$ is the nondecreasing rearrangement of $h$ with respect to the binary order. By the rearrangement inequality,
\[
  \sum_{x\in V}f(x)h(x) \le\sum_{j=0}^{2^n-1}jb_j =\sum_{x\in V}\binord(x)h^*(x).
\]
This gives the first inequality in~\eqref{eq:rearrangement}.

For the second inequality in~\eqref{eq:rearrangement}, observe that for every $s\in\R$, the set $\{x\in V:h^*(x)\le s\}$ is a binary initial segment of the same size as $\{x\in V:h(x)\le s\}$. By~\eqref{eq:edge-isoperimetry},
\[
  |\partial\{h^*\le s\}|\le|\partial\{h\le s\}|.
\]
Each edge $\{x,y\}$ with $h(x)\le h(y)$ belongs to $\partial\{h\le s\}$ precisely when $h(x)\le s<h(y)$. Integrating over $s$ therefore gives
\[
  \EE_1(h^*)=\int_{\R}|\partial\{h^*\le s\}|\,ds \le\int_{\R}|\partial\{h\le s\}|\,ds=\EE_1(h).\qedhere
\]
\end{proof}

\begin{proof}[Proof of Theorem~\ref{thm:main}]
Fix a numbering $f$ of $Q_n$ and $1<r<2$. By summing~\eqref{eq:mixture} over all edges in $E$, we obtain
\begin{equation}\label{eq:integral}
  \EE_r(f)=\frac{r(r-1)(2-r)}{2} \int_0^\infty \HH_t(f)t^{r-3}\,dt.
\end{equation}
Since $\binord$ is affine, Proposition~\ref{prop:compare} and Lemma~\ref{lem:rearrangement} give
\begin{equation}\label{eq:chain}
  \HH_t(f)\ge\VV_t(f)\ge\VV_t(\binord)=\HH_t(\binord) \qquad\text{for every }t>0.
\end{equation}
Combining~\eqref{eq:integral} and~\eqref{eq:chain}, we obtain $\EE_r(f)\ge\EE_r(\binord)$.

Suppose that $\EE_r(f)=\EE_r(\binord)$. By~\eqref{eq:integral}, the continuous nonnegative function $t\mapsto\HH_t(f)-\HH_t(\binord)$ has integral zero against the positive weight $t^{r-3}$. Thus equality holds throughout \eqref{eq:chain} for every $t>0$.

Take $t=2^n-1$. For every numbering $g$ of $Q_n$, we have $\EE_\infty(g)\le t$, so $\HH_t(g)=\EE_2(g)$ by~\eqref{eq:cost}. Thus~\eqref{eq:chain} also gives $\EE_2(f)\ge\EE_2(\binord)$. For every $1<r\le2$, equality in $\EE_r(f)\ge\EE_r(\binord)$ therefore forces $\VV_t(f)=\HH_t(f)$. Since $t\ge\EE_\infty(f)$, Proposition~\ref{prop:compare} implies that $f$ is affine.

It is clear that coordinate permutations and complementations preserve the multiset of edge lengths. The equality statement thus follows from the standard fact that every affine numbering of $Q_n$ is obtained from $\binord$ by these operations. To see this, write $f(x)=c+\sum_{i=0}^{n-1}c_ix_i$. After complementing the coordinates with negative coefficients and permuting the coordinates, we may assume that $0<c_0<\cdots<c_{n-1}$, since $f$ is injective. Then $c=f(0)=0$ because the minimum label is zero. Every integer in $\{0,\ldots,2^n-1\}$ now has a unique representation as a subset sum of the coefficients. Thus $c_j$ is the smallest positive integer that is not a subset sum of $c_0,\ldots,c_{j-1}$. Induction gives $c_j=2^j$ for $0\le j<n$.
\end{proof}

\section{The cycle space and the energy comparison}\label{sec:cycle}

To prove Proposition~\ref{prop:compare}, we first express $\HH_t(f)$ and $\VV_t(f)$ as maxima over the same set of functions on the edges of $Q_n$.

We equip the spaces $\R^V$ and $\R^E$ of vertex and edge functions with the standard inner products and Euclidean norms. For $0\le i<n$, let $M_i=\{\{x,y\}\in E:x_i\ne y_i\}$ be the set of edges in direction $i$. Orient each $e\in M_i$ from the endpoint $e^-$ with $(e^-)_i=0$ to the endpoint $e^+$ with $(e^+)_i=1$. Define $D\colon\R^V\to\R^E$ by $(Du)(e)=u(e^+)-u(e^-)$. Its adjoint $D^*\colon\R^E\to\R^V$ is given by
\[
  (D^*p)(x)=\sum_{e\in E:\,e^+=x}p(e)-\sum_{e\in E:\,e^-=x}p(e).
\]
Thus $\ip{Du}{p}=\ip{u}{D^*p}$ for all $u\in\R^V$ and $p\in\R^E$.

For $p\in\R^E$, write $\|p\|_\infty=\max_{e\in E}|p(e)|$ and, for $t\ge0$, put $K_t=[-t,t]^E=\{p\in\R^E:\|p\|_\infty\le t\}$. We claim that for every $f\in\R^V$ and $t>0$,
\begin{equation}\label{eq:dual}
  \begin{aligned}
    \HH_t(f)&=\max_{p\in K_t} \left\{2\ip{Df}{p}-\norm p^2\right\},\\
    \VV_t(f)&=\max_{q\in K_t} \left\{2\ip{Df}{q}-\tfrac12\norm{D^*q}^2\right\}.
  \end{aligned}
\end{equation}
For the first identity in~\eqref{eq:dual}, observe that $2as-s^2=a^2-(a-s)^2$ for $a,s\in\R$. Hence the maximum of $2as-s^2$ over $|s|\le t$ is $\Phi_t(a)$ and is attained uniquely at $T_t(a)=\max\{-t,\min\{a,t\}\}$. Since $K_t=[-t,t]^E$, we have
\[
  \max_{p\in K_t}\bigl\{2\ip{Df}{p}-\norm p^2\bigr\} =\sum_{e\in E}\max_{|p(e)|\le t} \bigl\{2(Df)(e)p(e)-p(e)^2\bigr\} =\HH_t(f).
\]
The unique maximizer $p^*\in K_t$ is given by $p^*(e)=T_t((Df)(e))$ for every $e\in E$.

The second identity in~\eqref{eq:dual} is a standard duality formula for total variation on graphs~\cite[proof of Proposition~3.1]{KSS}. We give a direct proof for completeness. For every $h\in\R^V$ and $q\in K_t$, we have
\[
  \ip{h}{D^*q}=\ip{Dh}{q} \le\max_{v\in K_t}\ip{Dh}{v} =t\sum_{e\in E}|(Dh)(e)|=t\EE_1(h).
\]
Hence
\begin{equation}\label{eq:dual-bound}
  \begin{aligned}
    2\norm{f-h}^2+2t\EE_1(h) &\ge 2\norm{f-h}^2+2\ip{h}{D^*q}\\
    &=2\ip{Df}{q}-\tfrac12\norm{D^*q}^2 +2\norm{h-f+\tfrac12D^*q}^2.
  \end{aligned}
\end{equation}
Thus $\VV_t(f)\ge 2\ip{Df}{q}-\tfrac12\norm{D^*q}^2$ for every $q\in K_t$. Conversely, choose $q\in K_t$ maximizing $2\ip{Df}{q}-\tfrac12\norm{D^*q}^2$ and put $h=f-\tfrac12D^*q$. The last term in~\eqref{eq:dual-bound} then vanishes. To obtain equality in~\eqref{eq:dual-bound}, it remains to show that $\ip{Dh}{q}=t\EE_1(h)$.

Choose $v\in K_t$ such that $\ip{Dh}{v}=t\EE_1(h)$. For $0<\lambda\le1$, put $q_\lambda=(1-\lambda)q+\lambda v\in K_t$. Subtracting the identity in~\eqref{eq:dual-bound} for $q$ from the corresponding identity for $q_\lambda$ and using the maximality of $q$, we obtain
\[
  \begin{aligned}
    0\le 2\lambda\bigl(t\EE_1(h)-\ip{Dh}{q}\bigr)=2\ip{Dh}{q_\lambda-q}\le 2\norm{h-f+\tfrac12D^*q_\lambda}^2 =\tfrac{\lambda^2}{2}\norm{D^*(v-q)}^2.
  \end{aligned}
\]
Dividing by $\lambda$ and letting $\lambda\to0$ gives $\ip{Dh}{q}=t\EE_1(h)$, proving the second identity in~\eqref{eq:dual}.

Let $\Z=\ker D^*$ and $\B=\operatorname{im}D$ be the real cycle space and cut space of $Q_n$, respectively. We have the orthogonal decomposition $\R^E=\B\oplus\Z$~\cite[Definition~2]{DKO}.

\begin{lemma}\label{lem:cycle}
For every $q\in\R^E$, there exists $p\in q+\Z$ such that
\begin{equation}\label{eq:cycle}
  \|p\|_\infty\le\|q\|_\infty \quad\text{and}\quad 2\norm p^2\le\norm{D^*q}^2.
\end{equation}
\end{lemma}

A \emph{two-dimensional face} of $Q_n$ is the subgraph induced by fixing all but two coordinates. Let $\faces$ denote the set of all such faces. For $F\in\faces$ with free coordinates $i<j$ and $a,b\in\{0,1\}$, let $v_{ab}$ be the unique vertex of $F$ with $(v_{ab})_i=a$ and $(v_{ab})_j=b$. For $s\in\{0,1\}$, define $a_s,b_s\colon\faces\times\R^E\to\R$ by $a_s(F,p)=p(\{v_{0s},v_{1s}\})$ and $b_s(F,p)=p(\{v_{s0},v_{s1}\})$. These are the values of $p$ on the four edges of $F$. For each $F\in\faces$, define $\alpha_F,\beta_F\colon\R^E\to\R$ by $\alpha_F(p)=a_1(F,p)-a_0(F,p)$ and $\beta_F(p)=b_1(F,p)-b_0(F,p)$.

In the expansion of $\tfrac12\norm{D^*p}^2$, each edge $e$ contributes $\tfrac12p(e)^2$ at each of its endpoints. Each unordered pair of distinct edges $e,e'$ incident to a vertex $x$ contributes $p(e)p(e')$ if both edges enter $x$ or both leave $x$, and $-p(e)p(e')$ otherwise. Every such pair lies in a unique two-dimensional face of $Q_n$.

Fix $F\in\faces$ and write $a_s=a_s(F,p)$ and $b_s=b_s(F,p)$ for $s\in\{0,1\}$. Taking the vertices of $F$ in the order $v_{00},v_{10},v_{01},v_{11}$, we find that the four pairs of incident edges of $F$ contribute a total of
\[
  a_0b_0-a_0b_1-a_1b_0+a_1b_1 =(a_1-a_0)(b_1-b_0)=\alpha_F(p)\beta_F(p).
\]
Summing over $\faces$ gives, for every $p\in\R^E$,
\begin{equation}\label{eq:squares}
  \tfrac12\norm{D^*p}^2 =\norm p^2+\sum_{F\in\faces}\alpha_F(p)\beta_F(p).
\end{equation}

\begin{proof}[Proof of Lemma~\ref{lem:cycle}]
Put $t=\|q\|_\infty$ and choose $p$ of minimum Euclidean norm in $(q+\Z)\cap K_t$. Such a vector exists since $(q+\Z)\cap K_t$ is compact and contains $q$. By construction, $D^*p=D^*q$ and $\|p\|_\infty\le t$.

We claim that
\begin{equation}\label{eq:face-sign}
  \alpha_F(p)\beta_F(p)\ge0 \qquad\text{for every }F\in\faces.
\end{equation}
Fix $F\in\faces$ and write $a_s=a_s(F,p)$ and $b_s=b_s(F,p)$ for $s\in\{0,1\}$. Suppose that $\alpha_F(p)\beta_F(p)<0$. Replacing $p$ and $q$ by $-p$ and $-q$ if necessary, we may assume that $a_1>a_0$ and $b_0>b_1$.

Choose $0<\varepsilon<\min\{a_1-a_0,b_0-b_1\}$. Define $w\in\R^E$ by setting
\[
  (a_0(F,w),a_1(F,w),b_0(F,w),b_1(F,w)) =(a_0+\varepsilon,a_1-\varepsilon,b_0-\varepsilon,b_1+\varepsilon)
\]
and $w(e)=p(e)$ for every edge $e$ outside $F$. At each vertex of $F$, the two incident edges of $F$ contribute $\varepsilon$ and $-\varepsilon$ to $D^*(w-p)$ by the definition of $D^*$. Thus $D^*(w-p)=0$ and $w\in p+\Z=q+\Z$.

By the choice of $\varepsilon$, both $a_0(F,w)$ and $a_1(F,w)$ belong to $[a_0,a_1]$, and both $b_0(F,w)$ and $b_1(F,w)$ belong to $[b_1,b_0]$. Thus $w\in K_t$. On the other hand,
\[
  \norm w^2-\norm p^2 =-2\varepsilon\bigl((a_1-a_0)+(b_0-b_1)-2\varepsilon\bigr)<0,
\]
contradicting the minimality of $\norm p$. This proves~\eqref{eq:face-sign}.

Since every summand in~\eqref{eq:squares} is now nonnegative, we obtain $2\norm p^2\le\norm{D^*p}^2=\norm{D^*q}^2$, proving~\eqref{eq:cycle}.
\end{proof}

\begin{proof}[Proof of Proposition~\ref{prop:compare}]
Fix $f\in\R^V$ and $t>0$. Let $q\in K_t$ attain the maximum for $\VV_t(f)$ in~\eqref{eq:dual}. By Lemma~\ref{lem:cycle}, there is a $p\in q+\Z$ satisfying~\eqref{eq:cycle}. Then $p\in K_t$ and $\ip{Df}{p-q}=\ip{f}{D^*(p-q)}=0$. Hence
\begin{equation}\label{eq:compareproof}
  \VV_t(f)=2\ip{Df}{p}-\tfrac12\norm{D^*q}^2 \le 2\ip{Df}{p}-\norm p^2\le\HH_t(f).
\end{equation}

Suppose now that $f(x)=c+\sum_{i=0}^{n-1}c_ix_i$. Let $p^*$ be the maximizer for $\HH_t(f)$ in~\eqref{eq:dual}. For every $e\in M_i$, we have $p^*(e)=T_t((Df)(e))=T_t(c_i)$. By the definition of $D^*$, $ (D^*p^*)(x)=\sum_{i=0}^{n-1}(2x_i-1)T_t(c_i).$ Thus for $e\in M_i$, we have
\[
  (DD^*p^*)(e) =2\sum_{j=0}^{n-1}\bigl((e^+)_j-(e^-)_j\bigr)T_t(c_j) =2T_t(c_i)=2p^*(e).
\]
Taking $q=p^*$ in the second formula in~\eqref{eq:dual} gives
\[
  \VV_t(f)\ge 2\ip{Df}{p^*}-\tfrac12\ip{DD^*p^*}{p^*} =2\ip{Df}{p^*}-\norm{p^*}^2=\HH_t(f).
\]
Combining this with~\eqref{eq:compareproof} yields $\VV_t(f)=\HH_t(f)$.

Conversely, suppose that $t\ge\EE_\infty(f)$ and $\VV_t(f)=\HH_t(f)$. Then equality holds throughout \eqref{eq:compareproof}. Since $\|Df\|_\infty=\EE_\infty(f)\le t$, we have $Df\in K_t$. As
\[
  2\ip{Df}{p}-\norm p^2 =\norm{Df}^2-\norm{Df-p}^2,
\]
the unique maximizer for $\HH_t(f)$ in~\eqref{eq:dual} is $Df$. Thus equality in the second inequality of~\eqref{eq:compareproof} forces $p=Df$. Equality in the first gives $2\norm p^2=\norm{D^*q}^2=\norm{D^*p}^2$. For every $F\in\faces$,
\[
  \alpha_F(Df)=\beta_F(Df) =f(v_{11})-f(v_{10})-f(v_{01})+f(v_{00}).
\]
Since $p=Df$ and $\norm{D^*p}^2=2\norm p^2$, it follows from~\eqref{eq:squares} that
\[
  0=\tfrac12\norm{D^*p}^2-\norm p^2 =\sum_{F\in\faces}\alpha_F(Df)\beta_F(Df) =\sum_{F\in\faces}\alpha_F(Df)^2.
\]
Thus $\alpha_F(Df)=\beta_F(Df)=0$ for every $F\in\faces$. Thus $Df$ takes the same value on opposite edges of every face. As the choice of $F$ is arbitrary, $Df$ is constant on each $M_i$. Denote this constant by $c_i$. Summing $Df$ along a shortest path from $0$ to $x$ gives $f(x)=f(0)+\sum_{i=0}^{n-1}c_ix_i$, as required.
\end{proof}

\section{Further remarks}\label{sec:large}

The remaining part of Harper's problem is to determine which numberings of $Q_n$ minimize $\EE_r$ for $2<r<\infty$.

\begin{example}
For $n\ge3$, let $A_n$ be the numbering obtained from $\binord$ by interchanging the labels $4j-1$ and $4j$ for each $1\le j<2^{n-2}$. Write $v_k=\binord^{-1}(k)$ for $0\le k<2^n$. For each $0\le i<n$, let
\[
  B_i=\bigl\{\{v_0,v_{2^i}\}, \{v_{2^n-1-2^i},v_{2^n-1}\}\bigr\}\subseteq M_i.
\]
For every edge $e=\{x,y\}\in M_i$, we have $|\binord(y)-\binord(x)|=2^i$ and it is easy to verify that
\[
  |A_n(y)-A_n(x)|=
  \begin{cases}
    2^i+1,& \text{if } e\in M_i\setminus B_i \text{ and } i\in\{0,1\},\\
    2^i-1,& \text{if } e\in B_i \text{ and } 2\le i<n,\\
    2^i,& \text{otherwise}.
  \end{cases}
\]
Since $|B_i|=2$ and $|M_i\setminus B_i|=2^{n-1}-2$, it follows that
\begin{equation}\label{eq:energy-difference}
  \begin{aligned}
    \EE_r(A_n)-\EE_r(\binord) &=\sum_{i=0}^1 |M_i\setminus B_i| \bigl((2^i+1)^r-2^{ir}\bigr) +\sum_{i=2}^{n-1}|B_i| \bigl((2^i-1)^r-2^{ir}\bigr)\\
    &=(2^{n-1}-2)(3^r-1) -2\sum_{i=2}^{n-1}\bigl(2^{ir}-(2^i-1)^r\bigr).
  \end{aligned}
\end{equation}
Fix $r>2$. By the mean value theorem applied to $x\mapsto x^r$ on $[2^{n-1}-1,2^{n-1}]$, there exists $\xi_n\in(2^{n-1}-1,2^{n-1})$ such that
\[
  2^{(n-1)r}-(2^{n-1}-1)^r =r\xi_n^{r-1}>r(2^{n-1}-1)^{r-1}.
\]
Since $r-1>1$, this implies the right-hand side of  \eqref{eq:energy-difference} is negative for all sufficiently large $n$. Hence $\EE_r(A_n)<\EE_r(\binord)$ for all such $n$.
\end{example}

\begin{remark}
In Lemma~\ref{lem:cycle}, the constant $2$ in~\eqref{eq:cycle} is best possible for every $n\ge1$. Let $q$ be the indicator function of $M_0$. Then $q=Du$ for $u(x)=x_0$, and $(D^*q)(x)=2x_0-1$. Since $q\in\B=\Z^\perp$, every $p\in q+\Z$ satisfies
\[
  2\norm p^2=2\norm q^2+2\norm{p-q}^2 \ge 2\norm q^2=2^n=\norm{D^*q}^2.
\]
Equality holds for $p=q$.
\end{remark}

\section*{Declaration of AI use}
\addcontentsline{toc}{section}{Declaration of AI use}

The author used ChatGPT (OpenAI) in the research and writing of this paper. Through a series of interactions with the author, ChatGPT generated a proof of the main theorem. It also assisted with the literature search and prepared successive drafts of the manuscript. The author proposed the cycle space approach to the comparison of the two energies (Proposition~\ref{prop:compare}), reviewed the proof, and revised the manuscript. The author takes full responsibility for the contents of this paper.

\end{document}